%% file: paper.tex
\documentclass[11pt,a4paper]{article}

\input{research-preamble.tex}

\input{common-macros.tex}

\numberwithin{theorem}{subsection}
\renewcommand{\thesubsection}{\arabic{subsection}}

\title{Step-2 Sub-Riemannian Structures on Spin 7-Manifolds and Orbifold Fibrations}
\author{Daniel Disney}
\date{December 2026}

\begin{document}

\maketitle

\begin{abstract}
We prove that a spin 7-manifold carries a smooth rank-4 step-2 distribution $\D$ transverse to any prescribed rank-3 distribution $\V$, and hence admits a codimension-3 step-2 sub-Riemannian structure. Consequently, when $\V$ is the vertical distribution of an almost free 3-dimensional compact Lie group action, or of a Seifert fibration over a 4-orbifold, $\D$ is isomorphic to the pullback of the tangent orbibundle of the base. This applies in particular to the Seifert fibrations on the highly connected 7-manifolds of Goette--Kerin--Shankar \cite{GoetteKerinShankar2020} and shows that the classical construction of a sub-Riemannian structure on the standard 7-sphere is mirrored on all exotic 7-spheres.
\end{abstract}

\subsection{Introduction}

At its core, the existence of a sub-Riemannian structure on a manifold permits the total traversal of the manifold along paths whose tangents are constrained. Limiting the permitted directions of motion gives rise to a new distance function and a global, often highly nontrivial, metric structure that reflects the underlying constraints.

These structures arise naturally in control theory and robotic motion planning, where restrictions on the available motions determine how a system can move between configurations. They appear in mechanics by describing the reorientation of a falling cat through changes of shape while maintaining zero angular momentum \cite{Montgomery2002}. Applications also extend to mathematical models of visual perception, in which sub-Riemannian structures have been used to describe perceptual completion, illusory contours and certain geometric optical illusions \cite{CittiSarti2006,FranceschielloEtAl2019}. Alongside these applications, the subject has close connections with contact geometry, geometric analysis and the topology of smooth manifolds. 

The existence, classification, and explicit construction of such structures are fundamental problems in sub-Riemannian geometry. In particular, understanding how the topology and geometry of the underlying manifold limit the possible sub-Riemannian structures, and conversely how such structures influence the global geometry, remains a central theme in the field. In this paper, we investigate such questions on spin 7-manifolds, with particular attention to structures adapted to fibrations and to their existence on exotic spheres.

The standard 7-sphere carries a natural sub-Riemannian structure arising from the quaternionic Hopf fibration and given by the pullback of the tangent bundle of the base. Exotic 7-spheres are smooth manifolds that are homeomorphic but not diffeomorphic to the standard 7-sphere. The original motivating question for this work was whether these exotic spheres also admit sub-Riemannian structures analogous to the classical one on the standard 7-sphere.

The only previously known exotic 7-sphere with such a structure is the Gromoll--Meyer sphere $\Sigma^7_{GM}$, which is unique among exotic spheres, distinguished by its biquotient presentation \cite{GMsphereCurvature,KapZillerGMonlyBiquotient}. Using this, Bauer, Furutani and Iwasaki constructed a sub-Riemannian structure on $\Sigma^7_{GM}$ \cite{codim3GM} analogous to that of the standard 7-sphere. Their verification of bracket generation required a detailed pointwise calculation. Our main result recovers the existence of such a structure, while in Section~\ref{sec:GM} we also construct a different rank-4 distribution on the Gromoll--Meyer sphere whose step-2 property follows from a single Lie algebra calculation on $\Sp(2)$.

When considering the other exotic 7-spheres with no biquotient presentation, we use the work of Goette, Kerin and Shankar, who constructed an infinite family of 2-connected 7-manifolds admitting Seifert fibrations over 4-orbifolds \cite{GoetteKerinShankar2020}. The family contains representatives of every diffeomorphism class of homotopy 7-sphere, and thus, every exotic 7-sphere. Consequently, our main result implies that a sub-Riemannian structure analogous to the classical structure on the standard 7-sphere exists on all exotic 7-spheres.

\begingroup
\renewcommand{\thetheorem}{A}
\begin{theorem}\label{thm:main}
  Let $M$ be a smooth spin $7$-manifold and let $\V\subset TM$ be any smooth rank-3 subbundle. Then there exists a smooth rank-$4$ step-2 distribution $\D\subset TM$ such that
  \[
  TM=\D\oplus\V.
  \]
  Moreover, $\D$ may be chosen arbitrarily $C^0$-close to the orthogonal complement of $\V$ with respect to any prescribed Riemannian metric on $M$.
\end{theorem}
\endgroup

When $\V$ is the vertical bundle of an almost free action or a Seifert fibration, the distribution $\D$ is transverse to the orbits or fibre directions. Thus, with respect to the associated quotient map, the distribution is isomorphic to the pullback of the tangent orbibundle of the base, precisely the analogue of the classical construction on the standard 7-sphere; see Section~\ref{sec:orbifold} for details.

Given that all spin 7-manifolds admit a smooth rank-3 distribution due to a result of \textcite{AlbaneseMilivojevic2023}, we have the following corollary.
\begingroup
\renewcommand{\thetheorem}{B}
\begin{corollary}\label{cor:closed}
  Every smooth spin $7$-manifold admits a smooth rank-4 step-2 distribution.
\end{corollary}
\endgroup

We note that although existence of sub-Riemannian structures on the Goette--Kerin--Shankar manifolds is implied by Corollary~\ref{cor:closed}, it is Theorem~\ref{thm:main} that gives the transversality of the distribution to the vertical bundle of the Seifert fibration, giving the additional geometric structure of the distribution as the pullback of the tangent orbibundle of the base.

\emph{Acknowledgements:} This work was completed as part of an EPSRC-funded PhD studentship under the supervision of Martin Kerin, whose guidance, encouragement and many helpful discussions were invaluable. The author is also grateful to Francesca Tripaldi for providing valuable improvements and suggestions.

\subsection{Notes on sub-Riemannian geometry}

The distance between two points on a Riemannian manifold can be defined as the infimum of the lengths of all smooth curves connecting them. In sub-Riemannian geometry, this notion is adapted by restricting to curves whose permitted tangents are constrained.

Let $M$ be a smooth manifold. A \emph{smooth distribution} on $M$ is a smooth subbundle $\D\subset TM$. In sub-Riemannian geometry the fibres of a distribution $\D_p$ specify the permitted tangent directions at $p\in M$. We define $\D^{(1)}=\D$ and inductively $\D^{(k+1)}=\D^{(k)}+[\D,\D^{(k)}]$ for $k\geqslant 1$. We call $\D$ \emph{bracket-generating} if $\D^{(k)}=TM$ for some $k$, and call it \emph{step-k} if $k$ is the minimal integer such that $\D^{(k)}=TM$. In particular, a distribution $\D$ is step-2 if $\D+[\D,\D]=TM$.

By the Chow--Rashevskii theorem \parencite{Chow1939,Rashevskii1938}, any two points in the same connected component of $M$ can be joined by a piecewise smooth curve tangent to $\D$ when $\D$ is bracket-generating. This ensures global traversability along the permitted directions specified by $\D$. After choosing a smooth positive-definite bundle metric $g_\D$ on $\D$, one obtains a length function on such curves and hence the Carnot--Carathéodory distance on connected components of $M$, yielding a metric space called a \emph{sub-Riemannian manifold}. 

\[
d(p,q)=
\inf_{\gamma}
\left\{
\int_0^1
\sqrt{g_{\mathcal D}\bigl(\dot\gamma(t),\dot\gamma(t)\bigr)}
\,dt
\;\middle|\; \gamma(0)=p,\, \gamma(1)=q,\, \dot\gamma(t)\in\mathcal D_{\gamma(t)}
\right\}
\]

The pair $(\D,g_\D)$ is called a \emph{sub-Riemannian structure} on $M$. The \emph{step} of the sub-Riemannian structure is that of the underlying distribution and  the \emph{codimension} of the sub-Riemannian structure is given by $\mathrm{rank}(TM)-\mathrm{rank}(\D)$. 

When $(M,g_{TM})$ is a Riemannian manifold $g_\D$ need not be specified and is assumed to be inherited from $(M,g_{TM})$ as the restriction $g_\D=g_{TM}|_\D$, in which case the sub-Riemannian structure is completely determined by the bracket-generating distribution $\D$ itself. As such the study of the existence of sub-Riemannian structures on a Riemannian manifold is equivalent to the study of the existence of bracket-generating distributions. Indeed, the results in this paper speak only to the existence of such distributions, with the existence of an associated sub-Riemannian structure as an immediate consequence.

Fibrations provide a classical setting for sub-Riemannian geometry. Given a smooth fibration
\[
F\longrightarrow M\overset{\pi}{\longrightarrow}B,
\]
the vertical distribution is $\V=\ker(d\pi)$. If a distribution $\D\subset TM$ satisfies
\[
TM=\D\oplus\V,
\]
then for every $p\in M$ the differential restricts to an isomorphism
\[
d\pi_p|_{\D_p}:\D_p\overset{\cong}{\longrightarrow}T_{\pi(p)}B.
\]
Thus $\D$ is isomorphic to the pullback of the tangent bundle of the base. When brackets of $\D$-vector fields generate the vertical directions, $\D$ is bracket-generating and, after choosing a bundle metric on $\D$, defines a codimension-$\mathrm{rank}(\V)$ sub-Riemannian structure on the total space. Classical examples of this construction include the Hopf fibrations, while more general examples arise from almost free compact Lie group actions. This viewpoint relates the sub-Riemannian geometry of the total space to the topology of the fibration and to the way in which $\D$-brackets recover the fibre directions.

\subsection{The \texorpdfstring{$h$}{h}-principle for step-2 distributions}
In this section we shall discuss how one can obtain a step-2 distribution as a deformation of a distribution that may not initially be bracket-generating. This is done via an h-principle argument. An $h$-principle allows certain differential problems to be reduced to topological ones by establishing that every formal solution to a differential relation is homotopic, through formal solutions, to a genuine solution.

For $\D$ a distribution on $M$, the \emph{Levi bracket} of $\D$ is the smooth alternating 2-tensor 
\[
  \mathcal L_\D:\D\times \D \longrightarrow TM/\D, \qquad
  \mathcal L_\D(U, V):=[U,V] \bmod \D, \qquad 
  U,V\in\Gamma(\D).
\]
The distribution $\D$ is step-2 precisely when any $v\in T_pM$ can be written as 
\[
v = u + \sum_{i}[X_i,Y_i]_p, \qquad u\in\D_p, \qquad X_i,Y_i\in\Gamma(\D),
\] 
equivalently, the image of $\mathcal L_\D$ spans $TM/\D$ fibrewise. In this case, we call $(\D,\mathcal L_\D)$ \emph{genuine step-2 data}. 

A \emph{formal bracket} of a distribution $\D$ is a smooth alternating 2-tensor
\[
  \beta_\D:\D\times\D \longrightarrow TM/\D.
\]
If the image of $\beta_\D$ spans $TM/\D$ fibrewise, we call the pair $(\D,\beta_\D)$ \emph{formal step-2 data}.


The following theorem of Mart\'inez-Aguinaga and del Pino \cite{MartinezAguinagaDelPino2021} establishes the $h$-principle for step-2 distributions in dimensions at least four.

\begin{theorem}[Mart\'inez-Aguinaga--del Pino]\label{thm:hprinciple}
  Let $M$ be a smooth manifold of dimension at least four.  Smooth step-2 distributions on $M$ satisfy the complete $C^0$-close $h$-principle.
\end{theorem}

For our purposes, the relevant consequence is that the existence of formal step-2 data $(\D,\beta_\D)$ implies the existence of genuine step-2 data $(\widetilde\D,\mathcal L_{\widetilde\D})$ with underlying distribution $\widetilde\D$ arbitrarily $C^0$-close to $\D$.

We define the $C^0$-distance between two distributions as follows. Let $\D,\widetilde\D\subset TM$ be smooth rank-$k$ distributions and fix a Riemannian metric $g$ on $M$. For each $p\in M$, let
\[
  \pr_{\D_p},\pr_{\widetilde\D_p}\colon T_pM\longrightarrow T_pM
\]
denote the $g$-orthogonal projections onto $\D_p$ and $\widetilde\D_p$, respectively. Define the pointwise distance by
\[
\operatorname{dist}_p(\D_p,\widetilde\D_p)
=
\sup_{\substack{v\in T_pM\\ \|v\|=1}}
\left\|\pr_{\D_p}(v)-\pr_{\widetilde\D_p}(v)\right\|.
\]
The $C^0$-distance between the two distributions is
\[
d_{C^0}(\D,\widetilde\D)
=
\sup_{p\in M}
\operatorname{dist}_p(\D_p,\widetilde\D_p).
\]
We say that one can find a distribution arbitrarily $C^0$-close to $\D$ if, for every $\varepsilon>0$, there exists a distribution $\widetilde\D$ such that
\[
d_{C^0}(\D,\widetilde\D)<\varepsilon.
\]

For later use, we record the precise consequence of Martínez-Aguinaga--del Pino in rank 4 and dimension 7.

\begin{corollary}\label{cor:criterion}
Let $M$ be a smooth 7-manifold and let $\D\subset TM$ be a smooth rank-4 subbundle. If there exists a smooth alternating $2$-tensor
\[
  \beta: \D\times\D\longrightarrow TM/\D
\]
whose image spans $TM/\D$ fibrewise, then $M$ admits a smooth rank-4 step-2 distribution arbitrarily $C^0$-close to $\D$.
\end{corollary}

\subsection{Some \texorpdfstring{$G_2$}{G2} linear algebra}

We briefly recall the linear algebra underlying a $G_2$-structure. Let $\mathbb O$ denote the octonions and let
\[
\operatorname{Im}\mathbb O
=
\{x\in\mathbb O\,\,|\,\operatorname{Re}(x)=0\}
\cong\mathbb R^7
\]
be the space of imaginary octonions. The octonionic norm induces an inner product $g_0$ on $\operatorname{Im}\mathbb O$, and octonionic multiplication determines a cross product
\[
\times\colon
\operatorname{Im}\mathbb O\times\operatorname{Im}\mathbb O
\longrightarrow
\operatorname{Im}\mathbb O, \qquad
x\times y=\operatorname{Im}(xy).
\]
For imaginary octonions this satisfies
\[
x\times y=-y\times x,
\qquad
x\times y\perp x,y, 
\qquad
|x\times y|^2
=
|x|^2|y|^2-g_0(x,y)^2.
\]
The associated alternating $3$-form is
\[
\varphi_0(x,y,z)=g_0(x\times y,z).
\]
After choosing a suitable oriented orthonormal basis $(e_1,\ldots,e_7)$ of $\operatorname{Im}\mathbb O$ with dual basis $(e^1,\ldots,e^7)$, we use the convention $e^{ijk}=e^i\wedge e^j\wedge e^k$ and write
\[
\varphi_0
=
e^{123}+e^{145}+e^{167}+e^{246}
-e^{257}-e^{347}-e^{356}.
\]
The exceptional Lie group $G_2$ may be characterised as the automorphism group of the octonions, or equivalently as the subgroup of $\GL(\operatorname{Im}\mathbb O)$ preserving $\varphi_0$. A \emph{$G_2$ vector space} is a $7$-dimensional real vector space $W$ equipped with a $3$-form $\varphi$ which, after a suitable choice of basis, takes the form $\varphi_0$ above. It determines uniquely a metric $g_\varphi$ and a cross product
\[
\times\colon W\times W\longrightarrow W
\]
characterised by
\[
g_\varphi(x\times y,z)=\varphi(x,y,z).
\]

A $G_2$-structure on a smooth $7$-manifold $M$ is a smooth choice of such a $G_2$ vector space structure on each tangent space. Equivalently, it is given by a smooth $3$-form pointwise equivalent to $\varphi_0$
\[
\varphi\in\Omega^3(M).
\]
Thus every tangent space of a manifold carrying a $G_2$-structure is pointwise modelled by the imaginary octonions. The associated metrics and cross products vary smoothly with the point and therefore determine a Riemannian metric $g_\varphi$ and a smooth bundle map
\[
\times\colon TM\times TM\longrightarrow TM;
\]
see, for example, \textcite{BrownGray1967}.

The topological condition required for the existence of such a structure is particularly simple in dimension $7$.

\begin{theorem}[Gray \cite{Gray1969}]\label{thm:spin-g2}
Every smooth spin $7$-manifold admits a $G_2$-structure.
\end{theorem}

Moreover, if a Riemannian metric $g$ on $M$ is prescribed, the $G_2$-structure may be chosen compatible with $g$, so that $g_\varphi=g$ \cite{CrowleyNordstrom2015}.

The next lemma is the central algebraic observation.

\begin{lemma}\label{lem:projected-cross-product}
Let $(W,\varphi,g,\times)$ be a $7$-dimensional $G_2$ vector space and let $V\subset W$ be any $3$-dimensional subspace. Writing $\pr_V\colon W\to V$ for the $g$-orthogonal projection, define the smooth alternating 2-tensor
\[
\beta_V\colon V^\perp\times V^\perp\longrightarrow V,
\qquad
\beta_V(x,y)=\pr_V(x\times y).
\]
Then $\beta_V$ is surjective. 
\end{lemma}

We highlight that no compatibility between $V$ and the $G_2$-structure is required.

\begin{proof}
  Choose an orthonormal basis $(v_1,v_2,v_3)$ of $V$. Set
  \[
  e_1=v_1,
  \qquad
  e_2=v_2,
  \qquad
  e_3=e_1\times e_2.
  \]
  Since $v_3$ is perpendicular to $e_1$ and $e_2$, there exist $c,s\in\mathbb R$ with $c^2+s^2=1$ and a unit vector $e_4$ perpendicular to $\Span \{e_1,e_2,e_3\}$ such that
  \[
  v_3=ce_3+se_4.
  \]
  In the case that $s=0$, choose any unit $e_4\perp\Span \{e_1,e_2,e_3\}$. We then extend this to a $G_2$-adapted orthonormal basis by setting
  \[
  e_5=e_1\times e_4,
  \qquad
  e_6=e_2\times e_4,
  \qquad
  e_7=-e_3\times e_4.
  \]
  With respect to this basis,
  \[
  \varphi
  =
  e^{123}+e^{145}+e^{167}+e^{246}
  -e^{257}-e^{347}-e^{356}.
  \]
  
  For $h_1=-se_3+ce_4$, we have $V^\perp=\Span\{h_1,e_5,e_6,e_7\}$. Furthermore, we compute
  \[
  \beta_V(e_6,e_7)=v_1,
  \qquad
  \beta_V(e_5,e_7)=-v_2,
  \qquad
  \beta_V(h_1,e_7)=-v_3.
  \]
  
  Letting $v=\lambda_1v_1+\lambda_2v_2+\lambda_3v_3\in V$, we have by bilinearity
  \[
  \begin{aligned}
    \beta_V(\lambda_1e_6-\lambda_2e_5-\lambda_3h_1,e_7)
    &=
    \lambda_1\beta_V(e_6,e_7)
    -\lambda_2\beta_V(e_5,e_7)
    -\lambda_3\beta_V(h_1,e_7)\\
    &=
    \lambda_1v_1+\lambda_2v_2+\lambda_3v_3\\
    &=v.
  \end{aligned}
  \]
  Thus every vector in $V$ lies in the image of $\beta_V$, and hence $\beta_V$ is surjective.
\end{proof}

\subsection{Proofs of the existence theorems}

We are now in a position to prove the main existence theorems for smooth rank-4 step-2 distributions on spin $7$-manifolds. The key idea is to exploit the surjectivity of the projected cross product established in Lemma~\ref{lem:projected-cross-product} to construct formal step-2 data, which can then be upgraded to genuine step-2 data using the $h$-principle.

\begin{proof}[Proof of Theorem~\ref{thm:main}]
  Fix a Riemannian metric $g$ on a smooth spin $7$-manifold $M$ and by Theorem~\ref{thm:spin-g2} choose a $G_2$-structure $(\varphi,g,\times)$ compatible with this metric. Let $\V\subset TM$ be a smooth rank-3 subbundle and define fibrewise
  \[
  \beta_p:\V^\perp_p\times\V^\perp_p\longrightarrow\V_p,
  \qquad
  \beta_p(x,y)=\pr_{\V_p}(x\times y).
  \]
  Since both the $G_2$ cross product and the orthogonal projection onto $\V_p$ are smooth, and $\beta_p$ is surjective for every $p\in M$ by Lemma~\ref{lem:projected-cross-product}, these fibrewise maps assemble into a smooth alternating 2-tensor
  \[
  \beta:\V^\perp\times\V^\perp\longrightarrow\V\cong TM/\V^\perp,
  \]
  whose image spans $\V\cong TM/\V^\perp$ by surjectivity. Hence, $(\V^\perp,\beta)$ is formal step-2 data. Corollary~\ref{cor:criterion} then guarantees the existence of genuine step-2 data $(\D,\mathcal L_\D)$, where $\D$ is a smooth rank-4 step-2 distribution arbitrarily $C^0$-close to $\V^\perp$.
  
  Finally one has transversality of $\D$ and $\V$ since if there exists some unit vector $v\in\D_p\cap\V_p$, then $\pr_\D v=v$ and $\pr_{\V^\perp} v=0$ and therefore
  \[\|\pr_\D v-\pr_{\V^\perp} v\|=\|v-0\|=1,\]
  contradicting the fact that $\D$ may be chosen arbitrarily $C^0$-close to $\V^\perp$. Therefore, as $\D_p\cap\V_p$ is a vector space we must have $\D_p\cap\V_p=\{0\}$ and hence transversality.
\end{proof}

In order to show the existence of a smooth rank-4 step-2 distribution on any spin 7-manifold, it suffices to establish the existence of a smooth rank-3 distribution and then apply Theorem~\ref{thm:main}.

\begin{proof}[Proof of Corollary~\ref{cor:closed}]
  For an orientable $7$-manifold $M$, a sufficient condition for admitting a smooth rank-3 distribution is the vanishing of the fifth integral Stiefel--Whitney class \cite{AlbaneseMilivojevic2023},
  \[
  W_5(TM)=\beta\bigl(w_4(TM)\bigr)\in H^5(M;\mathbb Z),
  \]
  where 
  \[
  \beta\colon H^4(M;\mathbb Z/2)\longrightarrow H^5(M;\mathbb Z)
  \] 
  is the integral Bockstein homomorphism. For spin manifolds the class $W_5(TM)$ vanishes automatically. Indeed, if $M$ is spin then the first Pontryagin class admits the integral half-Pontryagin class called the first spin characteristic class,
  \[
  q_1(TM)=\frac{1}{2}p_1(TM)\in H^4(M;\mathbb Z),
  \] 
  whose mod-$2$ reduction is the 4th Stiefel--Whitney class \cite{CrowleyNordstrom2019}, 
  \[ 
  \rho_2\bigl(q_1(TM)\bigr)=w_4(TM).
  \] 
  Thus $w_4(TM)$ lies in the image of $\rho_2$. By exactness of the Bockstein sequence,
  \[
  H^4(M;\mathbb Z) \xrightarrow{\rho_2} H^4(M;\mathbb Z/2) \xrightarrow{\beta} H^5(M;\mathbb Z) \xrightarrow{\times 2} H^5(M;\mathbb Z),
  \]
  one has $W_5(TM)=\beta\bigl(w_4(TM)\bigr)=0$.
  It follows that $M$ admits a smooth rank-$3$ distribution $\V$, to which we can apply Theorem~\ref{thm:main} to obtain a smooth rank-$4$ step-2 distribution $\D$ transverse to $\V$. Indeed, with any chosen Riemannian metric on $M$, one can take such a distribution to be $C^0$-close to $\V^\perp$.
\end{proof}

\subsection{Locally free actions and orbifold quotients}\label{sec:orbifold}

We recall that an action is \emph{almost free} if all stabilisers are finite. If a compact 3-dimensional Lie group $K$ acts smoothly, effectively, and almost freely on a spin 7-manifold $M$, then, since the stabilisers are finite, the orbit tangent spaces naturally form a smooth rank-3 subbundle $\V$ such that
\[
  \V_p=T_p(K\cdot p)\subset T_pM.
\]
The quotient $B=M/K$ is a smooth 4-dimensional orbifold and the quotient map $\pi\colon M\to B$ is an orbifold submersion. These are standard facts about almost free actions; see, for example, \cite{AdemLeidaRuan2007}.

The following corollary asserts that for such an action there exists a smooth rank-4 step-2 distribution on the spin 7-manifold that is transverse to the orbit distribution. In fact, this distribution is isomorphic to the pullback of the tangent orbibundle of the orbifold quotient. 

\begin{corollary}\label{cor:action}
Let a compact 3-dimensional Lie group act smoothly, effectively and almost freely on a smooth spin 7-manifold $M$, and let $\pi\colon M\to B=M/K$ be the quotient map. Then $M$ admits a smooth rank-4 step-2 distribution $\D$ such that
\[
  TM=\D\oplus\ker(d\pi).
\]
Consequently, there exists a bundle isomorphism
\[
  \D\longrightarrow\pi^*TB.
\]
\end{corollary}

\begin{proof}
Apply Theorem~\ref{thm:main} to the vertical distribution $\V=\ker(d\pi)$. The final statement follows from the fibrewise isomorphism $d\pi_p|_{\D_p}:\D_p\to T_{\pi(p)}B$ since $\D$ is transverse to the vertical distribution.
\end{proof}

The group-action formulation does not cover every quotient of interest. A Seifert fibration is a regular Riemannian foliation with compact leaves. Its leaf space is a smooth orbifold and the tangent spaces to its leaves form a smooth vector subbundle. Using the same argument as above, we obtain the following corollary.

\begin{corollary}\label{cor:seifert}
Let $\pi\colon M\longrightarrow B$ be a Seifert fibration with 3-dimensional leaves, where $M$ is a spin 7-manifold. Then $M$ admits a smooth rank-4 step-2 distribution $\D$ transverse to the leaves. In particular, we obtain a bundle isomorphism
\[
  \D\longrightarrow\pi^*TB.
\]
\end{corollary}

\begin{remark}\label{remark-horizontal-lift}
  After choosing a Riemannian or orbifold metric $g_B$ on the base or leaf space, one can equip $M$ with the Riemannian metric $g_M=(\pi^*g_B)|_{\D}\oplus g_{\V}$ where $g_\V$ is any smooth metric on $\V$. For this metric, we have
  \[
  \D=\ker(d\pi)^\perp.
  \]
 The metric construction ensures that $d\pi|_{\D}$ is fibrewise isometric. Therefore, $\pi:M\to B$ is a Riemannian submersion, in the orbifold sense when appropriate, and in particular, the horizontal distribution is precisely the chosen transverse distribution $\D$. That is, $\D$ is the horizontal lift of the tangent orbibundle of the base, and the sub-Riemannian structure on $M$ is compatible with the Riemannian submersion structure.
\end{remark}

\subsection{The Goette--Kerin--Shankar manifolds}

A large family of manifolds that fits into the framework of Corollary~\ref{cor:seifert} is provided by the Goette--Kerin--Shankar manifolds \cite{GoetteKerinShankar2020}. These manifolds are $2$-connected, and hence spin, and admit a Seifert fibration over a smooth 4-orbifold, with generic fibre $S^3$.
\[
  \pi\colon
  M^7_{\underline a,\underline b}
  \longrightarrow
  B^4_{\underline a,\underline b}
\]

\begin{corollary}\label{cor:gks}
Every Goette--Kerin--Shankar manifold $M^7_{\underline a,\underline b}$ admits a smooth rank-4 step-2 distribution $\D$ that is transverse to the leaves of the Seifert fibration. Moreover, we have a bundle isomorphism to the pullback of the tangent orbibundle of the base
\[
\D \longrightarrow \pi^* TB^4_{\underline a,\underline b}.
\]
\end{corollary}

The classical example of a smooth rank-4 step-2 distribution on a 7-manifold is provided by the standard 7-sphere $S^7$ using the Hopf fibration $S^3\to S^7\to S^4$, where the distribution arises as the horizontal lift of the tangent bundle of $S^4$. As the existence of such a distribution is a property of the smooth structure of $S^7$, a question naturally arose: do the other exotic 7-spheres also admit smooth rank-4 step-2 distributions arising from the horizontal lift of the tangent bundle of a suitable base manifold or orbifold under an analogous fibration structure?

The only previously known exotic 7-sphere to admit such a distribution is the Gromoll--Meyer sphere $\Sigma^7_{GM}$ \cite{codim3GM}, which is the total space of an $S^3$-bundle over $S^4$, with the distribution realised as the horizontal lift of the tangent bundle of the base $S^4$. The Gromoll--Meyer sphere admitting a sub-Riemannian structure analogous to that of the classical Hopf fibration on $S^7$ was a significant development, providing an explicit example beyond the standard 7-sphere.

Corollary~\ref{cor:gks} shows that all Goette--Kerin--Shankar manifolds, and in particular all exotic 7-spheres, admit smooth rank-4 step-2 distributions transverse to the leaves of their corresponding Seifert fibration and by Remark~\ref{remark-horizontal-lift} are realised as horizontal lifts of the tangent orbibundle of the base 4-orbifold. That is, they carry a codimension-3 step-2 sub-Riemannian structure analogous to that of the classical structure on $S^7$ and the structure on the Gromoll--Meyer sphere of Bauer, Furutani, and Iwasaki.

\subsection{The Gromoll--Meyer sphere}\label{sec:GM}

Our main result establishes the existence of a smooth rank-4 step-2 distribution and is inherently non-explicit. In the case of the Gromoll--Meyer sphere, however, its biquotient presentation allows one to construct such a distribution explicitly, providing a new example of a smooth rank-4 step-2 distribution on the Gromoll--Meyer sphere.

In 1974 Gromoll and Meyer constructed an exotic 7-sphere as a biquotient of $\Sp(2)$ \cite{GMsphereCurvature}. They observed the free action of $S^3\times S^3$ on $\Sp(2)$ given by
\[
(q_1,q_2)\cdot g=\TwoMatrix{q_1}{0}{0}{1}g\TwoMatrix{\overline{q_2}}{0}{0}{\overline{q_2}}
\]
along with the resulting quotient space $\Sp(2)/\!/(S^3\times S^3)$, diffeomorphic to $S^4$. Associated to this principal $(S^3\times S^3)$-bundle over $S^4$ is the $S^3$-bundle over $S^4$
\[
S^3 \longrightarrow \Sigma^7_{GM}:=\Sp(2)/\!/\Delta S^3 \longrightarrow S^4,
\]
where they identify the total space to be the second Milnor sphere \cite{MilnorOriginal}, now known as the Gromoll--Meyer sphere $\Sigma^7_{GM}$.

In 2017 Bauer, Furutani and Iwasaki constructed a smooth rank-4 step-2 distribution on $\Sigma^7_{GM}$ \cite{codim3GM}. They take the distribution to be the horizontal lift of the tangent bundle of $S^4$ into $T\Sigma^7_{GM}$ with respect to the bi-invariant metric on $\Sp(2)$ and show pointwise that it satisfies the step-2 bracket-generating condition. 

We note that their distribution arises from the orthogonal complement of the vertical distribution of the $S^3$ fibres and is precisely the setting of Corollary~\ref{cor:seifert}. However, we need not only consider this particular distribution. In the example below we instead consider a prescribed rank-3 distribution which is not the vertical distribution, from which we can construct the orthogonal complement that is already step-2 with no deformation via the $h$-principle required. The distribution we obtain this way is non-transverse to the $S^3$ fibres and provides a new example of a smooth rank-4 step-2 distribution on the Gromoll--Meyer sphere.

\begin{lemma}
  There exists a smooth rank-4 step-2 distribution on the Gromoll--Meyer sphere not transverse to the $S^3$ fibres.
\end{lemma}
\begin{proof}
We take $\Sp(2)$ with the bi-invariant metric and consider its Lie algebra given by
\[
\mathfrak{sp}(2)=\left\{\TwoMatrix{\alpha}{-\overline{\beta}}{\beta}{\gamma}\,\middle|\,\alpha,\gamma\in\Ima\mathbb{H},\,\beta\in\mathbb{H}\right\}.
\]
For $\pi:\Sp(2)\to \Sigma^7_{GM}$ the projection onto the Gromoll--Meyer sphere and $\varphi_\Delta$ the associated quotienting action of $\Delta S^3$ on $\Sp(2)$, the vertical distribution at $q\in\Sp(2)$ is given by
\[
\K_q := \ker(d\pi_q) = \left\{d(R_q)_{Id}\TwoMatrix{v}{0}{0}{0}-d(L_q)_{Id}\TwoMatrix{v}{0}{0}{v}\,\middle|\,v\in\Ima\mathbb{H}\right\}.
\]
Taking $q=\SmallTwoMatrix{x}{y}{w}{z}$, we consider the distributions
\begin{align*}
\D_q &= \left\{d(L_q)_{Id}\TwoMatrix{0}{-\overline{\beta}}{\beta}{0}\,\middle|\,\beta\in\mathbb{H}\right\} \\
\V_q &= \D_q^\perp\cap\K_q^\perp=\left\{d(L_q)_{Id}\TwoMatrix{\alpha}{0}{0}{\gamma}\,\middle|\,\alpha,\gamma\in\Ima\mathbb{H}, \, x\alpha\overline{x}+y\gamma\overline{y}=\alpha+\gamma \right\}.
\end{align*}
We claim and later prove that $\D\cap\K=\{0\}$ and each of $\D$, $\V$, and $\K$ is $\varphi_\Delta$-invariant. As such we have a $\varphi_\Delta$-invariant decomposition of the tangent bundle of $\Sp(2)$ into three distributions of rank $4$, $3$, and $3$, respectively
\[
T\Sp(2) = \D \oplus \V \oplus \K.
\]
We highlight that both $\D$ and $\V$ have trivial intersection with the kernel of $d\pi$, and also that $\D\subset\V^\perp$, meaning that they project to well-defined orthogonal distributions that split the tangent bundle of the Gromoll--Meyer sphere
\[
T\Sigma^7_{GM} = d\pi(\D) \oplus d\pi(\V).
\]
This is the setting of Theorem~\ref{thm:main}, with prescribed rank-3 distribution $d\pi(\V)$ and orthogonal complement $d\pi(\D)$ for the quotient metric. In this case, $d\pi(\D)$ already satisfies the step-2 condition. Indeed, given local sections $X, Y$ of $d\pi(\D)$, let $\widehat{X},\widehat{Y}$ be their $\pi$-related lifts in $\D$. Then $[X,Y]_{\pi(q)}=d\pi_q([\widehat{X},\widehat{Y}]_q)$, and therefore
\begin{align*}
  \Span\{\mathcal{L}_{d\pi(\D)}(d\pi(\D),d\pi(\D))\} &= \Span\{d\pi\circ\mathcal{L}_\D(\D,\D)\} \bmod d\pi(\D) \\
  &= \Span\{d\pi(\D^\perp)\} \bmod d\pi(\D) \\
  &= T\Sigma^7_{GM}/d\pi(\D),
\end{align*}
where, for the second equality, we use left-invariant extensions to compute the Levi bracket. That is, for $\beta\in\mathbb H$, let $X_\beta$ be the left-invariant vector field given by 
\[
X_\beta(q)=d(L_q)_{Id}\TwoMatrix{0}{-\overline{\beta}}{\beta}{0}.
\]
The bracket of two such left-invariant vector fields is given by
\[
[X_\beta,X_\delta]_q=d(L_q)_{Id}\TwoMatrix{\overline{\delta}\beta-\overline{\beta}\delta}{0}{0}{\delta\overline{\beta}-\beta\overline{\delta}}.
\]
As $\beta$ and $\delta$ vary, these brackets span $\D_q^\perp\cong T_q\Sp(2)/\D_q$ for every $q\in\Sp(2)$.

Thus we have a smooth rank-4 step-2 distribution $d\pi(\D)$ on the Gromoll--Meyer sphere that does not arise from the vertical distribution of the $S^3$ fibres. In fact, the vertical distribution of the $S^3$ fibres at $\pi(q)\in\Sigma^7_{GM}$ is given by
\[
  \F_{\pi(q)} = \left\{ d\pi_q\left(d(R_q)_{Id}\TwoMatrix{v_1}{0}{0}{0} - d(L_q)_{Id}\TwoMatrix{v_2}{0}{0}{v_2}\right)  \,\middle|\, v_1,v_2\in\Ima\mathbb{H} \right\}.
\]
At $q_0=\frac{1}{\sqrt{2}}\SmallTwoMatrix{1}{1}{-1}{1}$, taking $v_1=2u$ and $v_2=u$ for $u\in\Ima\mathbb{H}$ gives
\[
d\pi_{q_0}\left(d(L_{q_0})_{Id}\SmallTwoMatrix{0}{u}{u}{0}\right)\in\F_{\pi(q_0)}\cap d\pi_{q_0}(\D_{q_0}).
\]
Since $d\pi_{q_0}$ is injective on $\D_{q_0}$, these vectors span a three-dimensional space. As $\dim\F_{\pi(q_0)}=3$, it follows that $\F_{\pi(q_0)}\subset d\pi_{q_0}(\D_{q_0})$. Therefore, the entire vertical distribution of the $S^3$ fibres is contained in the rank-4 distribution $d\pi(\D)$ at $\pi(q_0)$ so they cannot be transverse.

It remains for us to prove the claim that $\D\cap\K=\{0\}$ and $\varphi_\Delta$-invariance of the decomposition $T\Sp(2) = \D \oplus \V \oplus \K$.

\emph{Proof of Claim.}

The trivial intersection of $\D$ and $\K$ can be seen by taking an element $d(L_q)_{Id}X\in\mathcal{D}_q\cap\K_q$ for some $X\in\mathfrak{sp}(2)$, for each $q=\SmallTwoMatrix{x}{y}{w}{z}\in\Sp(2)$ we have
\begin{align*}
    X&\in d(L_{q^{-1}})_q\K_q \\
    &=\left\{\Ad_{q^{-1}}\TwoMatrix{v}{0}{0}{0}-\TwoMatrix{v}{0}{0}{v}\,\middle|\,v\in\Ima\mathbb{H}\right\} \\
    &=\left\{\TwoMatrix{\overline{x}vx-v}{\overline{x}vy}{\overline{y}vx}{\overline{y}vy-v}\,\Bigg|\,v\in\Ima\mathbb{H}\right\}.
\end{align*}
However, since $X\in\mathcal{D}_{Id}$ its diagonal vanishes. Therefore, $v=\overline{x}vx=\overline{y}vy$ for some $v\in\Ima(\mathbb{H})$. If $v\neq0$, then by taking norms we obtain $|x|^2=|y|^2=1$, contradicting the fact that $q\in\Sp(2)$, as we must have $|x|^2+|y|^2=1$. Hence, $v=0$ and $\mathcal{D}_q\cap\K_q=\{0\}$ as required.

The $\varphi_\Delta$-invariance of $\D$ can be seen as follows. For any $X\in\D_{Id}$ and $k\in S^3$, we have
\begin{align*}
d(\varphi_\Delta(k))_q\circ d(L_q)_{Id}X&=\TwoMatrix{k}{0}{0}{1}qX\TwoMatrix{\overline{k}}{0}{0}{\overline{k}} \\
&= \TwoMatrix{k}{0}{0}{1}q\TwoMatrix{\overline{k}}{0}{0}{\overline{k}}\TwoMatrix{k}{0}{0}{k}X\TwoMatrix{\overline{k}}{0}{0}{\overline{k}} \\
&=d(L_{\varphi_\Delta(k)(q)})_{Id}\circ \Ad_{\SmallTwoMatrix{k}{0}{0}{k}}X\in\D_{\varphi_\Delta(k)(q)},
\end{align*}
where the final inclusion follows from the fact that
\[
  \Ad_{\SmallTwoMatrix{k}{0}{0}{k}}\TwoMatrix{0}{-\overline{\beta}}{\beta}{0}=\TwoMatrix{0}{-{\overline{k\beta\overline{k}}}}{k\beta\overline{k}}{0}\in\D_{Id}.
\]

The $\varphi_\Delta$-invariance of $\K$ follows from the definition as it is the kernel of the projection. Finally, the invariance of $\V$ follows from its definition $\V_q = \D_q^\perp\cap\K_q^\perp$, since both $\D$ and $\K$ are $\varphi_\Delta$-invariant and the action is isometric. Therefore, we have proved the desired claim.

\end{proof}

\printbibliography

\bigskip
\begingroup
\small
\textsc{Department of Mathematical Sciences, Durham University, United Kingdom}

\smallskip
\textit{Email address:}
\href{mailto:daniel.n.disney@durham.ac.uk}
     {\texttt{daniel.n.disney@durham.ac.uk}}
\par
\endgroup

\end{document}

%% file: research-preamble.tex
\usepackage[english]{babel}
\usepackage[style=alphabetic]{biblatex}
\usepackage{csquotes}
\usepackage{anyfontsize}
\usepackage{amssymb}
\usepackage{amsthm}
\usepackage{mathtools}
\usepackage{enumitem}
\usepackage{graphicx}
\usepackage{booktabs} 
\usepackage{array} 
\usepackage{float}
\usepackage{parskip}
\usepackage{fancyhdr}
\usepackage{stackrel}
\usepackage{enumerate}
\usepackage{tikz-cd}
\usepackage{faktor}
\usepackage{xcolor}
\usepackage{titlesec}
\usepackage{titletoc}
\usepackage[makeroom]{cancel}
\usepackage[hidelinks]{hyperref}
\usepackage[a4paper]{geometry}
\usepackage{longtable}

\titlecontents{unnumbered}
[0em]   
{\scshape}   
{}   
{}   
{\titlerule*[1pc]{.}\contentspage}   

\titlecontents{section}
[1.6em]
{\scshape}
{\contentslabel[\thecontentslabel.]{1.5em}}
{}
{\titlerule*[1pc]{.}\contentspage}

\titlecontents{subsection}
[4.1em]
{\scshape}
{\contentslabel{2.3em}}
{}
{\titlerule*[1pc]{.}\contentspage}

\titleformat{\section}
{\LARGE\centering\scshape}{\thesection.}{1ex}{} 

\titleformat{\subsection}
{\large\scshape}{\thesubsection}{1ex}{}[\vspace{0.1cm}\hrule]

%% file: common-macros.tex
\makeatletter
\newtheoremstyle{nodotdefinition}
{3pt}
{3pt}
{\normalfont}
{}
{\bfseries}
{}
{0.5em}
{}

\newtheoremstyle{nodotplain}
{3pt}
{3pt}
{\itshape}
{}
{\bfseries}
{}
{0.5em}
{}
\makeatother

\theoremstyle{nodotplain}
\newtheorem{theorem}{Theorem}
\newtheorem*{theorem*}{Theorem}

\newtheorem{corollary}[theorem]{Corollary}

\newtheorem{lemma}[theorem]{Lemma}
\theoremstyle{nodotdefinition}

\newtheorem{remark}[theorem]{Remark}
\newtheorem*{remark*}{Remark}

\DeclareFontFamily{U}{mathx}{\hyphenchar\font45}
\DeclareFontShape{U}{mathx}{m}{n}{
  <-> mathx10
}{}
\DeclareSymbolFont{mathx}{U}{mathx}{m}{n}
\DeclareMathAccent{\widecheck}{0}{mathx}{"71}

\DeclareMathOperator{\Ima}{Im}

\DeclareMathOperator{\Ad}{Ad}

\DeclareMathOperator{\Sp}{Sp}

\DeclareMathOperator{\Span}{span}

\DeclareMathOperator{\GL}{GL}

\newcommand{\D}{\mathcal D}

\newcommand{\F}{\mathcal F}
\newcommand{\K}{\mathcal K}

\newcommand{\V}{\mathcal V}

\newcommand{\pr}{\operatorname{pr}}

\newcommand{\SmallTwoMatrix}[4]{\left(\begin{smallmatrix}#1&#2\\#3&#4\end{smallmatrix}\right)}

\newcommand{\TwoMatrix}[4]{\begin{pmatrix}#1&#2\\#3&#4\end{pmatrix}}


%% file: refs.bib
@book{AdemLeidaRuan2007,
  author       = {Adem, Alejandro and Leida, Johann and Ruan, Yongbin},
  title        = {Orbifolds and Stringy Topology},
  series       = {Cambridge Tracts in Mathematics},
  volume       = {171},
  publisher    = {Cambridge University Press},
  location     = {Cambridge},
  year         = {2007},
  doi          = {10.1017/CBO9780511543081}
}

@article{AlbaneseMilivojevic2023,
  author       = {Albanese, Michael and Milivojevi{\'c}, Aleksandar},
  title        = {Corrigendum to ``{$\mathrm{Spin}^{h}$} and further generalisations of spin'' [J. Geom. Phys. 164 (2021) 104174]},
  journaltitle = {Journal of Geometry and Physics},
  volume       = {184},
  eid          = {104709},
  year         = {2023},
  doi          = {10.1016/j.geomphys.2022.104709}
}

@article{codim3GM,
  author       = {Bauer, Wolfram and Furutani, Kenro and Iwasaki, Chisato},
  title        = {A codimension 3 sub-{R}iemannian structure on the {G}romoll-{M}eyer exotic sphere},
  journaltitle = {Differential Geometry and its Applications},
  volume       = {53},
  pages        = {114--136},
  year         = {2017},
  doi          = {10.1016/j.difgeo.2017.05.010}
}

@article{BrownGray1967,
  author       = {Brown, Robert B. and Gray, Alfred},
  title        = {Vector cross products},
  journaltitle = {Commentarii Mathematici Helvetici},
  volume       = {42},
  pages        = {222--236},
  year         = {1967},
  doi          = {10.1007/BF02564418}
}

@article{Chow1939,
  author       = {Chow, Wei-Liang},
  title        = {{\"U}ber Systeme von linearen partiellen Differentialgleichungen erster Ordnung},
  journaltitle = {Mathematische Annalen},
  volume       = {117},
  pages        = {98--105},
  year         = {1939},
  doi          = {10.1007/BF01450011}
}

@article{CittiSarti2006,
  author       = {Citti, Giovanna and Sarti, Alessandro},
  title        = {A cortical based model of perceptual completion in the roto-translation space},
  journaltitle = {Journal of Mathematical Imaging and Vision},
  volume       = {24},
  pages        = {307--326},
  year         = {2006},
  doi          = {10.1007/s10851-005-3630-2}
}

@article{CrowleyNordstrom2015,
  author       = {Crowley, Diarmuid and Nordstr{\"o}m, Johannes},
  title        = {New invariants of {$G_2$}-structures},
  journaltitle = {Geometry \& Topology},
  volume       = {19},
  number       = {5},
  pages        = {2949--2992},
  year         = {2015},
  doi          = {10.2140/gt.2015.19.2949}
}

@article{CrowleyNordstrom2019,
  author       = {Crowley, Diarmuid and Nordstr{\"o}m, Johannes},
  title        = {The classification of 2-connected 7-manifolds},
  journaltitle = {Proceedings of the London Mathematical Society},
  volume       = {119},
  number       = {1},
  pages        = {1--54},
  year         = {2019},
  doi          = {10.1112/plms.12222}
}

@article{FranceschielloEtAl2019,
  author       = {Franceschiello, Benedetta and Mashtakov, Alexey and Citti, Giovanna and Sarti, Alessandro},
  title        = {Geometrical optical illusion via sub-{Riemannian} geodesics in the roto-translation group},
  journaltitle = {Differential Geometry and its Applications},
  volume       = {65},
  pages        = {55--77},
  year         = {2019},
  doi          = {10.1016/j.difgeo.2019.03.007}
}

@article{GoetteKerinShankar2020,
  author       = {Goette, Sebastian and Kerin, Martin and Shankar, Krishnan},
  title        = {Highly connected 7-manifolds and non-negative sectional curvature},
  journaltitle = {Annals of Mathematics},
  volume       = {191},
  number       = {3},
  pages        = {829--892},
  year         = {2020},
  doi          = {10.4007/annals.2020.191.3.3}
}

@article{Gray1969,
  author       = {Gray, Alfred},
  title        = {Vector cross products on manifolds},
  journaltitle = {Transactions of the American Mathematical Society},
  volume       = {141},
  pages        = {465--504},
  year         = {1969},
  doi          = {10.1090/S0002-9947-1969-0243469-5}
}

@article{GMsphereCurvature,
  author       = {Gromoll, Detlef and Meyer, Wolfgang},
  title        = {An exotic sphere with nonnegative sectional curvature},
  journaltitle = {Annals of Mathematics},
  series       = {2},
  volume       = {100},
  pages        = {401--406},
  year         = {1974},
  doi          = {10.2307/1971078}
}

@article{KapZillerGMonlyBiquotient,
  author       = {Kapovitch, Vitali and Ziller, Wolfgang},
  title        = {Biquotients with singly generated rational cohomology},
  journaltitle = {Geometriae Dedicata},
  volume       = {104},
  pages        = {149--160},
  year         = {2004},
  doi          = {10.1023/B:GEOM.0000022860.89824.2f}
}

@article{MilnorOriginal,
  author       = {Milnor, John},
  title        = {On manifolds homeomorphic to the {$7$}-sphere},
  journaltitle = {Annals of Mathematics},
  series       = {2},
  volume       = {64},
  pages        = {399--405},
  year         = {1956},
  doi          = {10.2307/1969983}
}

@book{Montgomery2002,
  author       = {Montgomery, Richard},
  title        = {A Tour of Subriemannian Geometries, Their Geodesics and Applications},
  series       = {Mathematical Surveys and Monographs},
  volume       = {91},
  publisher    = {American Mathematical Society},
  year         = {2002}
}

@article{Rashevskii1938,
  author       = {Rashevskii, P. K.},
  title        = {About connecting two points of a complete nonholonomic space by an admissible curve},
  journaltitle = {Uch. Zap. Ped. Inst. Libknehta},
  volume       = {2},
  pages        = {83--94},
  year         = {1938}
}

@misc{MartinezAguinagaDelPino2021,
  author        = {Mart{\'i}nez-Aguinaga, Javier and del Pino, {\'A}lvaro},
  title         = {Convex integration with avoidance and hyperbolic
                   {(4,6)} distributions},
  year          = {2021},
  eprint        = {2112.14632},
  archivePrefix = {arXiv},
  primaryClass  = {math.DG},
  doi           = {10.48550/arXiv.2112.14632}
}
